\documentclass[11pt]{article}
\usepackage[T1]{fontenc}
\usepackage{amsmath,amssymb,amsthm,mathtools,microtype}
\usepackage[numbers]{natbib}
\usepackage{authblk}
\usepackage[colorlinks,citecolor=blue,urlcolor=blue,linkcolor=blue]{hyperref}
\newtheorem{theorem}{Theorem}[section]
\newtheorem{lemma}[theorem]{Lemma}
\newtheorem{proposition}[theorem]{Proposition}

\numberwithin{equation}{section}
\newcommand{\E}{\mathbb E}
\newcommand{\Prob}{\mathbb P}
\newcommand{\R}{\mathbb R}
\newcommand{\F}{\mathcal F}
\newcommand{\eps}{\varepsilon}
\newcommand{\one}{\mathbf 1}
\newcommand{\dd}{\,\mathrm d}
\newcommand{\cD}{{}^{\mathrm C}D^\alpha}
\newcommand{\rD}{D^\alpha_{\mathrm{RL}}}
\title{Pathwise Nonuniqueness in the Rough Heston Model}
\author[]{Eyal Neuman\thanks{The author outlined the proof strategy. ChatGPT 6.2 assisted in developing the argument and formalizing the proof in Lean, which can be found here:
\href{https://github.com/eyaln13/rough-heston-lean}{Lean library},
\href{https://github.com/eyaln13/rough-heston-lean/blob/main/ROADMAP.md}{Roadmap of the Lean proof}.\newline
\textbf{Publication history.} On 25 November 2026, the author first announced
\href{https://github.com/eyaln13/rough-heston-lean/blob/main/rough-heston.pdf}{this paper} and its accompanying Lean library and made both publicly available
in his GitHub repository. Florian Huber independently obtained a similar result
around the same time using a different argument. The author and Huber have
agreed to submit their respective papers to arXiv on 1 December 2026.}}
\affil[]{Department of Mathematics, Imperial College London}

\date{25 November 2026}
\hypersetup{pdftitle={Pathwise Nonuniqueness in the Rough Heston Model},
  pdfauthor={Eyal Neuman},pdfsubject={Private research draft}}
\begin{document}
\maketitle

\begin{abstract}
We consider the square-root Volterra equation for the variance in the rough
Heston model. We construct two nonnegative continuous solutions driven
by the same Brownian motion. They start from the same initial variance
and differ with positive probability. The construction uses a decomposition into immigrant
processes and a change of measure that favors the growth of one
immigrant. A conditional estimate at the zero boundary controls the
effect of this change of measure on the competing solution. We obtain
the estimate from the singular limit of the fractional Riccati equation.
\end{abstract}

\section{Introduction}\label{sec:intro}

The rough Heston model describes the price of an asset whose
instantaneous variance depends on its past. The model developed by
\citet{ElEuchRosenbaum} retains the affine structure of Heston's model
while allowing the variance to have sample paths with H\"older
regularity below one half. Limits of nearly unstable Hawkes processes provide a
microstructural interpretation of its variance equation, as in \citet{JaissonRosenbaum} and
\citet{ElEuchFukasawaRosenbaum}. Under a risk-neutral pricing measure, with zero
interest rate, the model takes the form
\begin{equation}\label{eq:model}
\begin{aligned}
 \dd S_t &= S_t\sqrt{V_t}\dd W_t,\qquad
 \dd\langle W,B\rangle_t=\rho\dd t,\qquad S_0>0,\\
 V_t &= v_0+\kappa\int_0^t K_\alpha(t-s)(\theta-V_s)\dd s
       +\sigma\int_0^t K_\alpha(t-s)\sqrt{V_s}\dd B_s,
 & K_\alpha(t)&=\frac{t^{\alpha-1}}{\Gamma(\alpha)}.
\end{aligned}
\end{equation}
Here \(W\) and \(B\) are Brownian motions with respect to the same filtration
under the risk-neutral pricing measure, with instantaneous correlation
\(\rho\in[-1,1]\). The parameters satisfy \(v_0,\kappa,\theta,\sigma>0\) and
\(\alpha=H+\tfrac12\) for \(H\in(0,\tfrac12)\).
The original notation of \cite{ElEuchRosenbaum} corresponds to
\(\kappa=\lambda\) and \(\sigma=\lambda\nu\).
Setting \(\alpha=1\) recovers the classical model of \citet{Heston}.

\citet{ElEuchRosenbaum} derived the characteristic function of the
log-price through a fractional Riccati equation.
\citet[Theorem~6.1(i)]{AffineVolterra} established weak existence and
uniqueness in law for the variance in the affine Volterra framework.
The uniqueness argument uses an exponential-affine transform of
linear functionals of the variance path. A deterministic Riccati--Volterra
equation fixes this transform, which determines the finite-dimensional
distributions of \(V\). Thus all continuous weak solutions have the same law.
Pathwise uniqueness asks whether two solutions on the
same filtered space, with the same initial variance and Brownian driver,
coincide for all times almost surely.

The distinction between uniqueness in law and pathwise uniqueness also appears in the stochastic heat equation with a square-root noise coefficient and immigration. The nonnegative solutions of this equation are super-Brownian motion densities. \citet{Chen} constructed two such solutions with the same law, driven by the same space--time white noise. He interlaces two families of immigrants, conditions one immigrant to grow, and bounds the competing mass in its neighborhood. 

We follow the same sequence of steps in \eqref{eq:model}. For each
\(\eps>0\), we couple \(X^\eps,Y^\eps\) with the same initial variance
and Brownian deriving noise. The process \(Y^\eps\) solves the variance
equation in \eqref{eq:model}, and \(X^\eps\) solves its version with
pulses in place of the constant immigration \(\kappa\theta\).
Their driving martingales have quadratic covariation density
\(\sigma^2\sqrt{X^\eps Y^\eps}\). We change measure to favor the growth
of one immigrant in \(X^\eps\). To control the effect on \(Y^\eps\),
we estimate how likely it is to be positive shortly after a zero.

\citet{FriesenGerholdWiedermann} and \citet{BourdonJeannin} showed
that the rough Heston variance has an atom at zero at every positive
time, that is, \(\Prob(V_t=0)>0\) for every \(t>0\). We estimate the
probability that the variance is positive at time \(t+h\), conditional
on its being zero at time \(t\). We show that there exists a constant
\(\eta>0\) such that, for every compact interval \(I\subset(0,\infty)\),
there exist constants \(C_I,h_I>0\) for which
\begin{equation}\label{eq:intro-boundary}
 \Prob(V_{t+h}>0\mid V_t=0)\le C_I h^\eta,
 \qquad t\in I,\quad 0<h\le h_I.
\end{equation}

The bound \eqref{eq:intro-boundary} plays the role of Chen's estimate
on the competing mass near a growing immigrant. We show that for some
fixed \(r,\ell>0\), with probability bounded away from zero uniformly
for small \(\eps\), an immigrant (i.e., the response of the variance
equation in \eqref{eq:model} to a single pulse) contributes mass of at least
\(\ell\) to \(X^\eps\) at time \(r\), while \(Y^\eps\) is zero at that
same time. As \(\eps\downarrow0\), the cumulative immigration from the
pulses converges to \(t\mapsto\kappa\theta t\). In a subsequential weak
limit, both processes solve the variance equation in \eqref{eq:model}
with the same Brownian motion and differ with positive probability
(see \eqref{eq:uniform-separation}).

\begin{theorem}\label{thm:main}
Fix \(T>0\), \(\alpha\in(\tfrac12,1)\) and
\(v_0,\kappa,\theta,\sigma>0\). There exist a filtered probability
space \((\Omega,\mathcal F,(\mathcal F_t),\Prob)\), an
\((\mathcal F_t)\)-Brownian motion \(B\), and two continuous
nonnegative \((\mathcal F_t)\)-adapted solutions \(X,Y\) of the
variance equation in \eqref{eq:model}, with the same \(v_0\)
and driver \(B\), such that
\[
  \Prob\left(\sup_{0\le t\le T}|X_t-Y_t|>0\right)>0.
\]
Consequently, pathwise uniqueness fails for \eqref{eq:model} for every
\(\rho\in[-1,1]\).
\end{theorem}

\paragraph{Organization of the paper.}
The proof of Theorem~\ref{thm:main} is given in
Section~\ref{sec:limit}. Section~\ref{sec:boundary} derives the conditional estimate at the zero
boundary. Section~\ref{sec:cluster} studies a single immigrant under
size bias. Section~\ref{sec:coupling} constructs the coupling and proves
a separation bound uniform in the immigration mesh.

\section{Fractional transforms and the zero boundary}\label{sec:boundary}

Fix a finite horizon \(T>0\). We work with continuous adapted
variance processes with paths in \(C([0,T],\R_+)\). On
\(C([0,T],\R)\) we use the uniform norm
\[
 \|f\|_\infty=\sup_{0\le t\le T}|f(t)|
\]
and equip the nonnegative path space with the induced metric
\(d(f,g)=\|f-g\|_\infty\). Define 
\(b=\kappa\theta\), \(a=\sigma^2/2\), \(\beta=2\alpha-1\), and
\begin{equation}\label{eq:kernels}
 K(t)=K_\alpha(t)=\frac{t^{\alpha-1}}{\Gamma(\alpha)},\qquad
 L(t)=\frac{t^{-\alpha}}{\Gamma(1-\alpha)},\qquad t>0 .
\end{equation}
Since \(0<\alpha<1\), both kernels belong to \(L^1(0,T)\).
Moreover, \(K\in L^2(0,T)\) since
\(K(t)^2=\Gamma(\alpha)^{-2}t^{2\alpha-2}\) and
\(2\alpha-2>-1\) for \(\alpha>\tfrac12\).
We assign \(K,L\) the value zero at zero for pointwise convolutions
with measures. This convention does not affect any time integrals.
For locally integrable functions, \(f*g\) denotes the Volterra
convolution \((f*g)(t)=\int_0^t f(t-s)g(s)\dd s\) where defined.
The beta integral \citep[Section~5.12]{DLMF} gives \(K*L=1\) on
\((0,T]\).

In the rough Heston variance equation, the immigration rate is the
constant \(\kappa\theta\). To cover also the pulse approximation used
below, we replace \(\kappa\theta\) by a bounded, nonnegative measurable
function \(b\) on \([0,T]\). Since \(K*L=1\), setting
\(j=b+v_0L\in L^1(0,T)\) gives \(K*j=v_0+K*b\) on \((0,T]\).
For a continuous square-integrable martingale \(M\) starting at zero with quadratic
variation \(\langle M\rangle_t=\sigma^2\int_0^t V_s\dd s\), define
\[
 (K*\dd M)(t):=\int_0^t K(t-s)\dd M_s .
\]
By the It\^o isometry, the integral is well defined at each fixed \(t\) if
\(\sup_{s\le T}\E[V_s]<\infty\). With immigration rate \(b\), the variance
equation in \eqref{eq:model} takes the form in the first line of
\eqref{eq:inverse}. Convolving with \(L\), applying stochastic Fubini
\citep[Chapter~IV]{Protter}, and using \(L*K=1\) gives the second line.
\begin{equation}\label{eq:inverse}
 \begin{aligned}
 V&=K*j-\kappa K*V+K*\dd M\quad(t>0),
 &\dd\langle M\rangle_t&=\sigma^2V_t\dd t,\\
 (L*V)(t)&=\int_0^t j(s)\dd s-\kappa\int_0^t V_s\dd s+M_t,
 &j&=b+v_0L.
 \end{aligned}
\end{equation}
Conversely, convolving the second line of \eqref{eq:inverse} with \(K\)
and differentiating recovers the first.

Set \(j_0=j\). For \(0<t<T\) and a time lag \(0<h\le T-t\), define \(j_t(h)\) by
\begin{equation}\label{eq:history}
 j_t(h)=b(t+h)+v_0L(t+h)
         +\int_0^t\bigl(-L'(h+u)\bigr)V_{t-u}\dd u.
\end{equation}
To obtain \eqref{eq:history}, subtract the inverse equation at \(t\)
from that at \(t+h\) and split the convolution at \(t\).
Moving the contribution from \(s\in[0,t]\) to the right gives
\(\int_0^t \bigl(L(t-s)-L(t+h-s)\bigr)V_s\dd s\).
Differentiating this term with respect to \(h\) and setting \(u=t-s\)
gives the last term in \eqref{eq:history}.
Since \(V_0=v_0\) and \(\int_0^t(-L'(h+u))\dd u=L(h)-L(t+h)\),
\[
 0\le j_t(h)\le b(t+h)+
 \frac{h^{-\alpha}}{\Gamma(1-\alpha)}\sup_{0\le s\le t}V_s,
 \qquad 0<h\le T-t.
\]
The supremum is finite by continuity of \(V\), so \(j_t\in L^1(0,T-t)\)
almost surely since \(\alpha<1\) and \(b\) is bounded.

\subsection{Affine transforms}

For the Laplace transforms below, we use two types of finite nonnegative
Borel measures \(F\) on \([0,T]\). The point masses have the form
\(F=q_0\delta_0\), \(q_0\ge0\). The measures with a density have the form
\(F(\dd s)=f(s)\dd s\), where
\(f=f_0+\lambda L\) with \(f_0\) bounded and nonnegative and
\(\lambda\ge0\), so \(f\in L^1(0,T)\).
For a Borel function \(g\), define 
\((g*F)(t)=\int_{[0,t]}g(t-s)F(\dd s)\) whenever the integral exists,
and define \(F*g=g*F\). For the variance process \(V\) in
\eqref{eq:inverse}, \((F*V)(T)\) is finite because each continuous
path is bounded on \([0,T]\) and \(F\) is finite.

Let \(w\in L^2(0,T)\cap C((0,T])\) be the nonnegative solution to the Riccati equation 
\begin{equation}\label{eq:riccati}
 w=K*F-K*(\kappa w+a w^2).
\end{equation}
For nonnegative parameters \(q\) and \(\lambda\), we use the
measures \(q\delta_0\), \(q\dd s\), and
\(\bigl(q+\lambda(L(s)+\kappa)\bigr)\dd s\).
For \(F=m\delta_0+f(s)\dd s\), apply
\citet[Theorem~6.1(ii)]{AffineVolterra} with \(u=-m\), forcing \(-f\),
and \(\psi=-w\). This gives a unique nonnegative solution in \(L^2(0,T)\)
for each of the three measures. For \(q\ge0\), let \(w_q\) denote the
solution for \(F=q\delta_0\). If \(q>0\), \eqref{eq:riccati} gives
\(0\le w_q\le qK\).
Substitution of this bound into the same equation gives
\(w_q(s)=qK(s)(1+O(s^{2\alpha-1}))\) as \(s\downarrow0\).

Convolving the variance equation in \eqref{eq:inverse} with \(F\), substituting
\(K*F=w+K*(\kappa w+aw^2)\) from \eqref{eq:riccati}, and applying
stochastic Fubini \citep{Protter} gives
\begin{equation}\label{eq:transform-id}
 (F*V)(T)=(w*j)(T)+\int_0^T w(T-s)\dd M_s
                  +a\int_0^T w(T-s)^2 V_s\dd s.
\end{equation}
Since \(w\in L^2(0,T)\) and \(\sup_{s\le T}\E[V_s]<\infty\),
the last integral in \eqref{eq:transform-id} has finite expectation,
and the stochastic integral is square integrable by the It\^o isometry.
Fix \(T\) and define, for \(0\le t\le T\),
\[
 Z_t=\exp\left(-\int_0^t w(T-s)\dd M_s
               -a\int_0^t w(T-s)^2 V_s\dd s\right).
\]
Since \(a=\sigma^2/2\) and \(\dd\langle M\rangle_s=\sigma^2 V_s\dd s\),
\(Z\) is a stochastic exponential and hence a local martingale.
By \eqref{eq:transform-id}, \(Z_T=\exp((w*j)(T)-(F*V)(T))\).
The measure \(F\) assigns weight to the lag \(u\) before \(T\).
Define \(\check F_T(A)=F(\{u\in[0,T]:T-u\in A\})\) for every
Borel set \(A\subseteq[0,T]\). For example, \(F=q\delta_0\) gives
\(\check F_T=q\delta_T\). With this notation,
\((F*V)(T)=\int_{[0,T]}V_s\,\check F_T(\dd s)\).

To compute \(Z_t\), we split the weighted variance integral
\((F*V)(T)=\int_{[0,T]}V_s\,\check F_T(\dd s)\) over \([0,t)\)
and \([t,T]\). Restarting the variance equation \eqref{eq:inverse}
at \(0<t<T\) gives the equation for the shifted process
\(y\mapsto V_{t+y}\), with input \(j_t(y)\) from \eqref{eq:history}
and driving martingale \(y\mapsto M_{t+y}-M_t\).
Applying \eqref{eq:transform-id} at horizon \(T-t\)
to this process gives
\[
 \int_{[t,T]} V_s\,\check F_T(\dd s)
 =(w*j_t)(T-t)+\int_t^T w(T-s)\dd M_s
      +a\int_t^T w(T-s)^2V_s\dd s .
\]
Subtracting this identity from \eqref{eq:transform-id} leaves
\(\int_{[0,t)}V_s\,\check F_T(\dd s)\) on the left and restricts
the two integrals on the right to \([0,t]\). Rearranging and
exponentiating gives
\[
 Z_t=\exp\left((w*j)(T)-\int_{[0,t)} V_s\,\check F_T(\dd s)
           -\int_0^{T-t}w(T-t-y)j_t(y)\dd y\right).
\]
Both integrals in the exponent are nonnegative, so
\(Z_t\le\exp((w*j)(T))\), also at the endpoints by continuity.
Thus \(Z\) is a bounded martingale. Multiplying
\(\E[Z_T\mid\F_t]=Z_t\) by \(\exp(-(w*j)(T))\) yields
\begin{equation}\label{eq:conditional-transform}
 \E[e^{-(F*V)(T)}\mid\F_t]
 =\exp\left(-\int_{[0,t)}V_s\,\check F_T(\dd s)
             -\int_0^{T-t}w(T-t-y)j_t(y)\dd y\right),\qquad t<T .
\end{equation}
By \eqref{eq:history}, \(j_t(y)\) depends only on the variance path
up to time \(t\) and is therefore \(\F_t\)-measurable.
The first integral in \eqref{eq:conditional-transform} is finite
because \(V\) is continuous and \(\check F_T\) is a finite measure.
For the second integral, near \(y=0\) the factor \(w(T-t-y)\) is
bounded and \(j_t\) is integrable by the bound following \eqref{eq:history}.
Near \(y=T-t\), the same bound gives boundedness of \(j_t\), and
\(w\in L^1(0,T)\) since \(w\in L^2(0,T)\).

\subsection{The singular point transform}

For an integrable function \(g\) on \((0,T)\), its Riemann--Liouville
derivative of order \(\alpha\) is
\[
 \rD g(t)=\frac{\dd}{\dd t}(L*g)(t)
 =\frac{1}{\Gamma(1-\alpha)}\frac{\dd}{\dd t}
   \int_0^t (t-s)^{-\alpha}g(s)\dd s,
\]
where the derivative with respect to \(t\) is taken in the sense of
distributions on \((0,T)\). For continuous \(g\) on \([0,T]\), subtracting
its initial value gives the Caputo derivative of order \(\alpha\)
\citep{KilbasSrivastavaTrujillo},
$
 \cD g(s)=\bigl(\rD(g-g(0))\bigr)(s).
 $

Recall that \(w_q\) solves \eqref{eq:riccati} for
\(F=q\delta_0\). Define
$
 c_\alpha=
 \frac{2\beta\Gamma(1-\alpha)}{\sigma^2\Gamma(2-2\alpha)}.
$
\begin{lemma}\label{lem:riccati}
For \(q\ge0\) and \(u>0\), we have 
\(0\le w_q(u)\le c_\alpha u^{-\alpha}\). For each \(u>0\),
\(w_q(u)\) is nondecreasing in \(q\), and its limit
\(w_\infty(u)=\lim_{q\to\infty}w_q(u)\) satisfies
\[
 \lim_{u\downarrow0}u^\alpha w_\infty(u)=c_\alpha.
\]
\end{lemma}
\begin{proof}
Recall \(L\) from \eqref{eq:kernels}. The Marchaud representation of the
Riemann--Liouville derivative \citep[Theorem~4.2, equation~(4.2)]{WebbMarchaud}
gives, for \(g\) integrable on \((0,s)\) and smooth near \(s>0\),
\begin{equation}\label{eq:memory-derivative}
 \rD g(s)=L(s)g(s)+\int_0^s\bigl(-L'(v)\bigr)\bigl(g(s)-g(s-v)\bigr)\dd v .
\end{equation}
To obtain \eqref{eq:memory-derivative} under these local assumptions,
differentiate the truncated convolution and integrate by parts before
taking the limit at the singular endpoint.
For any such \(g\), suppose \(s\) is its first zero after an interval
of positivity, so \(g(s)=0\) and \(g(u)>0\) for \(0<u<s\). Then the term
\(L(s)g(s)\) vanishes. For each \(0<v<s\), we have
\(g(s)-g(s-v)=-g(s-v)<0\) and \(-L'(v)>0\). Thus the integral
in \eqref{eq:memory-derivative} is strictly negative and
\(\rD g(s)<0\). If \(g\) is continuous at zero, then
\(g(0)=\lim_{u\downarrow0}g(u)\ge0\) because \(g(u)>0\) on \((0,s)\).
Hence \(\cD g(s)=\rD g(s)-L(s)g(0)<0\).

In the first comparison we take \(g(u)=c_\alpha u^{-\alpha}-w_q(u)\).
A first zero of this \(g\) would be the first time \(s_*>0\) at which
\(w_q(s_*)=c_\alpha s_*^{-\alpha}\). To apply \eqref{eq:memory-derivative} at \(s_*\),
it suffices to verify the following local H\"older bound. For each \(s>0\),
there exist constants \(C,\delta>0\) and \(\alpha<\gamma\le1\) such that
\begin{equation}\label{eq:riccati-local-holder}
 |w_q(x)-w_q(y)|\le C|x-y|^\gamma
 \qquad  \textrm{for all } x,y>0,\ |x-s|<\delta,\ |y-s|<\delta.
\end{equation}
Since \(u\mapsto c_\alpha u^{-\alpha}\) is smooth near \(s\), the same
bound holds for \(g\) with a possibly larger constant. The integrand in
\eqref{eq:memory-derivative} is then \(O(v^{\gamma-\alpha-1})\)
as \(v\downarrow0\), which is integrable. To prove the local H\"older bound
\eqref{eq:riccati-local-holder}, recall that \(w_q\) solves
\eqref{eq:riccati} with \(F=q\delta_0\), the point mass of weight
\(q\ge0\) at zero. Defining \(P(z)=\kappa z+az^2\), we obtain
\(w_q=qK-K*P(w_q)\). Fix \(s>0\). For \(t\) near \(s\), split
the convolution at \(s/2\). The integral over \([0,s/2]\) is smooth
in \(t\). The remaining term is the Riemann--Liouville fractional
integral of order \(\alpha\) with lower limit \(s/2\),
\[
 \int_{s/2}^t K(t-u)P(w_q(u))\dd u
 =\frac{1}{\Gamma(\alpha)}\int_{s/2}^t(t-u)^{\alpha-1}P(w_q(u))\dd u .
\]
Since \(P(w_q)\) is bounded on compact intervals away from zero, this
integral is \(\alpha\)-H\"older near \(s\). The term \(qK\) is smooth
there, so \(w_q\) is also \(\alpha\)-H\"older near \(s\).
Since \(w_q\) is bounded near \(s\), \(P'(z)=\kappa+2az\) is bounded
on the range of \(w_q\) there. Thus, for \(x,y\) near \(s\), the mean
value theorem gives
\(
 |P(w_q(x))-P(w_q(y))|\le C|w_q(x)-w_q(y)|\le C'|x-y|^\alpha.
\)
Let \(h_q(u)=P(w_q(u))\) and fix \(s>0\). In the convolution
\((K*h_q)(t)\), decompose \(h_q(u)=h_q(s)+(h_q(u)-h_q(s))\).
The constant term gives \(h_q(s)\int_0^t K(v)\dd v\), whose derivative
at \(t=s\) is \(h_q(s)K(s)\). Differentiating the remaining term gives
\[
 (K*h_q)'(s)=h_q(s)K(s)+\int_0^s K'(v)\bigl(h_q(s-v)-h_q(s)\bigr)\dd v .
\]
Here \(h_q(s-v)-h_q(s)=O(v^\alpha)\) by the preceding H\"older bound.
Since \(K'(v)=O(v^{\alpha-2})\), the integrand is \(O(v^{2\alpha-2})\)
near zero. This bound is integrable because \(\alpha>1/2\) and is
uniform for \(s\) in compact subintervals of \((0,T)\). Thus \(w_q\)
is locally Lipschitz and we may take \(\gamma=1\) in \eqref{eq:riccati-local-holder}.

Let \(\phi(u)=c_\alpha u^{-\alpha}\). The fractional derivative of a
power gives \(\rD\phi=-a\phi^2\), and \(\phi>w_q\) near zero.
If \(\phi\) and \(w_q\) first met at \(s_*>0\), their difference
\(g=\phi-w_q\) would satisfy \(\rD g(s_*)<0\) by \eqref{eq:memory-derivative}.
But \(\phi(s_*)=w_q(s_*)\), so their equations give
\(\rD g(s_*)=\kappa w_q(s_*)\ge0\). The same argument orders the solutions
for two distinct values of \(q\), since \(w_q\sim qK\) near zero for
\(q>0\). Thus \(w_\infty(u)=\lim_{q\to\infty}w_q(u)\) exists for \(u>0\).

For \(\kappa=0\), equation \eqref{eq:riccati} with \(F=q\delta_0\)
reduces to \(w_q=qK-aK*w_q^2\). Fix \(u>0\) and define
\(z(t)=u^\alpha w_q(ut)\) for \(0<t\le1\). Since
\(K(ut)=u^{\alpha-1}K(t)\), the change of variables \(s=ur\)
in the convolution gives
\[
 z(t)=q u^{2\alpha-1}K(t)-a\int_0^t K(t-r)z(r)^2\dd r .
\]
Thus \(z\) solves the same Riccati equation with parameter
\(qu^\beta\), where \(\beta=2\alpha-1\). By uniqueness of the
solution to \eqref{eq:riccati}, \(z=w_{qu^\beta}\). Evaluating at \(t=1\) gives
\[
 w_q(u)=u^{-\alpha}w_{q u^\beta}(1).
\]
Letting \(q\to\infty\) at fixed \(u>0\) gives
\(w_\infty(u)=A u^{-\alpha}\), where \(A=w_\infty(1)\le c_\alpha\).
To see that \(A>0\), fix \(u_0>0\) sufficiently small that \(w_1(u_0)>0\),
which is possible since \(w_1(u)\sim K(u)>0\) as \(u\downarrow0\).
By monotonicity in \(q\), \(A=u_0^\alpha w_\infty(u_0)
\ge u_0^\alpha w_1(u_0)>0\).
The bound \(w_q(u)\le c_\alpha u^{-\alpha}\) gives
\(w_q\to w_\infty\) in \(L^1(0,T)\) by dominated convergence.
Since \(L\in L^1(0,T)\), also \(L*w_q\to L*w_\infty\) in \(L^1(0,T)\).
Their derivatives therefore converge in the sense of distributions on
\((0,T)\). The squared terms converge locally away
from zero. Hence \(\rD w_\infty=-a w_\infty^2\) away from zero,
and the fractional derivative of the power identifies \(A=c_\alpha\).

Let \(w_q^{(\kappa)}\) denote the Riccati solution with mean-reversion
coefficient \(\kappa\). The difference \(g=w_q^{(0)}-w_q^{(\kappa)}\) satisfies
\[
 g=K*\left(\kappa w_q^{(\kappa)}
     -a(w_q^{(0)}+w_q^{(\kappa)})g\right).
\]
In the norm \(\sup_{v\le u}v^{1-\alpha}|g(v)|\), the second
term is bounded by \(C u^\beta\) times that norm. Hence
\(g=O(u^\beta)\) at zero and the leading term for \(\kappa q>0\)
is \(\kappa q(K*K)(u)\). The derivative at a first zero of \(g\)
would equal \(\kappa w_q^{(\kappa)}\ge0\). It follows that
\(0\le g\le\kappa q K*K\). At age \(u\), scaling gives
\(u^\alpha w_q^{(\kappa)}(u)=w_{q u^\beta}^{(\kappa u^\alpha)}(1)\).
Fix \(q_*>0\) and take \(q=q_*u^{-\beta}\). The bound on \(g\)
then gives \(\liminf_{u\downarrow0}u^\alpha w_\infty^{(\kappa)}(u)
\ge w_{q_*}^{(0)}(1)\). Letting \(q_*\to\infty\) gives the lower bound
\(c_\alpha\).
\end{proof}

\begin{proposition}\label{prop:boundary}
Let \(V\) be a nonnegative continuous solution of \eqref{eq:inverse}
with initial variance \(V_0=v_0>0\) and constant immigration rate
\(b=\kappa\theta\), so that \(j(t)=\kappa\theta+v_0L(t)\).
For every compact \(I\subset(0,\infty)\) there exist constants
\(c,C,\eta,h_0>0\) such that for all \(t\in I\) and \(0<h\le h_0\),
\[
 \Prob(V_t=0)\ge c,\qquad
 \Prob(V_{t+h}>0\mid V_t=0)\le C h^\eta .
\]
\end{proposition}
\begin{proof}
Applying \eqref{eq:conditional-transform} at time zero with horizon \(t\)
and \(F=q\delta_0\) gives \(\E[e^{-qV_t}]=e^{-(w_q*j)(t)}\).
Lemma~\ref{lem:riccati} bounds the exponent uniformly over
\(t\in I\) and \(q\ge0\), since \(j=b+v_0L\) by \eqref{eq:inverse}.
Letting \(q\to\infty\) gives \(\Prob(V_t=0)\ge c>0\) uniformly on \(I\).
Fix \(t\in I\) and define \(Q_q\) by
\(\dd Q_q/\dd\Prob=e^{-qV_t}/\E[e^{-qV_t}]\).
Since \(q,V_t\ge0\), the numerator is at most one and equals one
on \(\{V_t=0\}\). Hence \(\E[e^{-qV_t}]\ge\Prob(V_t=0)\ge c\),
so \(\dd Q_q/\dd\Prob\le c^{-1}\) uniformly over \(q\ge0\) and \(t\in I\).
Set \(h_s=\sigma w_q(t-s)\sqrt{V_s}\) for \(0\le s<t\).
In \eqref{eq:transform-id}, take \(F=q\delta_0\) and horizon \(t\).
Substituting \(\dd M_s=\sigma\sqrt{V_s}\dd B_s\) and \(a=\sigma^2/2\)
and using the expression above for \(\E[e^{-qV_t}]\) gives
\[
 \frac{\dd Q_q}{\dd\Prob}
 =\exp\left(-\int_0^t h_s\dd B_s-\frac12\int_0^t h_s^2\dd s\right).
\]
This stochastic exponential is a true martingale on \([0,t]\):
it starts at one and its terminal value has expectation one.
By Girsanov's theorem \citep{RevuzYor},
\(B^{(q)}_s=B_s+\int_0^s h_u\dd u\) is Brownian under \(Q_q\).
Substituting \(\dd B_s=\dd B^{(q)}_s-h_s\dd s\) gives
\begin{equation}\label{eq:tilted-variance-martingale}
 \dd M_s=\sigma\sqrt{V_s}\dd B^{(q)}_s-\sigma^2w_q(t-s)V_s\dd s .
\end{equation}
Define \(f_q(s)=\E_{Q_q}[V_s]\). Substituting
\eqref{eq:tilted-variance-martingale} into the second line of
\eqref{eq:inverse} and taking \(Q_q\)-expectations gives, for \(s<t\),
\[
 (L*(f_q-v_0))(s)=\int_0^s
 \bigl(b-(\kappa+\sigma^2w_q(t-u))f_q(u)\bigr)\dd u .
\]
Here \(j=b+v_0L\) by \eqref{eq:inverse}, with \(b=\kappa\theta\).
Differentiating in \(s\) with \(q\) fixed gives the Caputo derivative
on the left, and hence
\begin{equation}\label{eq:conditional-mean}
 \cD f_q(s)+(\kappa+\sigma^2 w_q(t-s))f_q(s)=b,\qquad
 f_q(0)=v_0.
\end{equation}
By \eqref{eq:riccati-local-holder} with \(\gamma=1\), the map
\(s\mapsto w_q(t-s)\) is locally Lipschitz on \((0,t)\).
The same convolution argument used after \eqref{eq:memory-derivative}
therefore gives local Lipschitz continuity of \(f_q\).
Since \(V_s\ge0\), the density bound gives
\(f_q(s)=\E[(\dd Q_q/\dd\Prob)V_s]\le c^{-1}\E[V_s]\) for all \(s\le t\).
Taking expectations in \eqref{eq:model} and using \(K,V\ge0\) gives
\(\E[V_s]\le v_0+b\int_0^s K(u)\dd u=v_0+b s^\alpha/\Gamma(1+\alpha)\).
Hence
\begin{equation}\label{eq:tilted-mean-bound}
 f_q(s)\le M_I:=\frac1c\left(v_0+\frac{b(\sup I)^\alpha}{\Gamma(1+\alpha)}\right),
 \qquad  \textrm{for all }q\ge0, \, t\in I, \, 0\le s\le t .
\end{equation}

To bound the conditional mean (see \eqref{eq:backward-mean} below), we use the
deterministic comparison function \(s\mapsto A(t-s)^p\) on \(0\le s<t\). We choose the exponent
\(p\) so that this function is a supersolution of \eqref{eq:conditional-mean}
near \(t\) for sufficiently large \(q\) on each truncated interval below.
The constant \(A>0\) will be chosen independently of \(q\) and \(t\in I\).
With \(\beta=2\alpha-1\) as defined before \eqref{eq:kernels}, choose \(\beta<p<\alpha\) with
\begin{equation}\label{eq:exponent}
 d_p:=\frac{p\Gamma(\alpha-p)}{\Gamma(1-p)}<\sigma^2 c_\alpha .
\end{equation}
Such a \(p\) exists because \(d_p\) is continuous and
\(d_\beta=\sigma^2c_\alpha/2\). Fix \(u=t-s\) and
\(\phi(s)=(t-s)^p\). The Caputo derivative of \(\phi\) satisfies
\begin{equation}\label{eq:caputo-power-bound}
 \cD\phi(s)=-\frac{p}{\Gamma(1-\alpha)}
   \int_0^s v^{-\alpha}(u+v)^{p-1}\dd v
   \ \ge\ -d_p u^{p-\alpha}.
\end{equation}

Define \(c_-=(d_p+\sigma^2 c_\alpha)/2\), so that
\(d_p<c_-<\sigma^2 c_\alpha\) by \eqref{eq:exponent}.
Lemma~\ref{lem:riccati} gives
\(\sigma^2 u^\alpha w_\infty(u)>c_-\) for \(0<u\le h_0\), with
\(h_0<\inf I\). Fix \(0<\delta<h_0\). At each \(u\in[\delta,h_0]\)
we have \(\sigma^2u^\alpha w_q(u)>c_-\) for some finite \(q\),
and by continuity of \(w_q\) this inequality holds in a neighborhood
of \(u\). A finite cover of \([\delta,h_0]\) and monotonicity in \(q\)
therefore give, for all sufficiently large \(q\),
\begin{equation}\label{eq:riccati-lower-bound}
 \sigma^2 w_q(u)\ge c_-u^{-\alpha},\qquad \textrm{for all }  \delta\le u\le h_0 .
\end{equation}

For \(t-h_0\le s\le t-\delta\), combining the Caputo derivative bound
\eqref{eq:caputo-power-bound} and the lower bound on \(w_q\) in
\eqref{eq:riccati-lower-bound} with \(u=t-s\) gives
\[
 \cD(A\phi)(s)+(\kappa+\sigma^2w_q(t-s))A\phi(s)
 \ge A(c_- -d_p)(t-s)^{p-\alpha}.
\]
Since \(p<\alpha\) and \(0<t-s\le h_0\), we have
\((t-s)^{p-\alpha}\ge h_0^{p-\alpha}\). As \(c_->d_p\), choosing
\(A\ge b h_0^{\alpha-p}/(c_- -d_p)\) makes the right-hand side
at least \(b\) for every \(s\in[t-h_0,t-\delta]\).
Thus \(A\phi\) is a supersolution of the equation for \(f_q\) in
\eqref{eq:conditional-mean} on this interval.
Increase \(A\), if necessary, so that \(A>M_I/h_0^p\), with \(M_I\)
as in \eqref{eq:tilted-mean-bound}. For \(0\le s\le t-h_0\) we then have
\(A(t-s)^p\ge Ah_0^p>M_I\ge f_q(s)\). If the two functions first met at
a later \(s\le t-\delta\), the sign rule following \eqref{eq:memory-derivative}
would give \(\cD(A\phi-f_q)(s)<0\). At that point \(A\phi(s)=f_q(s)\),
so the displayed inequality and \eqref{eq:conditional-mean} give
\(\cD(A\phi-f_q)(s)\ge0\). Hence, setting \(u=t-s\), we obtain
for each \(0<\delta<h_0\) and all sufficiently large \(q\),
\begin{equation}\label{eq:tilted-backward-bound}
 f_q(t-u)=\E_{Q_q}[V_{t-u}]\le A u^p,\qquad \textrm{for all } \delta\le u\le t .
\end{equation}
The constant \(A\) is independent of \(q,\delta\), and \(t\in I\).
Fix \(t\in I\). As \(q\to\infty\), \(e^{-qV_t}\) equals one on
\(\{V_t=0\}\) and tends to zero on \(\{V_t>0\}\). Since \(V_t\ge0\)
and \(0\le e^{-qV_t}\le1\), bounded convergence gives
\(\E[e^{-qV_t}]\to\Prob(V_t=0)\ge c>0\). Thus
\[
 \frac{\dd Q_q}{\dd\Prob}=\frac{e^{-qV_t}}{\E[e^{-qV_t}]}
 \longrightarrow \frac{\one_{\{V_t=0\}}}{\Prob(V_t=0)}
 \quad\text{almost surely}.
\]
Now fix \(u\in[\delta,t]\) in \eqref{eq:tilted-backward-bound}.
Since \(V_{t-u}(\dd Q_q/\dd\Prob)\le V_{t-u}/c\) and \(V_{t-u}\) is
integrable, dominated convergence gives
\(\E_{Q_q}[V_{t-u}]\to\E[V_{t-u}\mid V_t=0]\le A u^p\).
Letting \(\delta\downarrow0\) extends the bound to
every \(u\in(0,t]\), giving
\begin{equation}\label{eq:backward-mean}
 \E[V_{t-u}\mid V_t=0]\le C u^p,\qquad 0<u\le t.
\end{equation}

Substituting \eqref{eq:backward-mean} into \eqref{eq:history} gives
\begin{equation}\label{eq:conditional-history-bound}
 \E[j_t(y)\mid V_t=0]\le C\left(1+
   \int_0^t (y+u)^{-1-\alpha}u^p\dd u\right)
 \le C'(1+y^{p-\alpha}).
\end{equation}
Fix a time lag \(0<h\le h_0\). We condition at time \(t\) and observe
the variance at time \(t+h\). Apply \eqref{eq:conditional-transform}
with terminal time \(T=t+h\) and \(F=q\delta_0\), so the integration
variable \(y\) ranges from \(0\) to \(T-t=h\).
With this point mass, \(\check F_T=q\delta_T\), so the integral over
\([0,t)\) vanishes. Define \(J_{q,h}=\int_0^h w_q(h-y)j_t(y)\dd y\).
Conditioning \eqref{eq:conditional-transform} on \(\{V_t=0\}\) gives
\[
 \E[1-e^{-qV_{t+h}}\mid V_t=0]
 =\E[1-e^{-J_{q,h}}\mid V_t=0]\le \E[J_{q,h}\mid V_t=0],
\]
since \(J_{q,h}\ge0\) and \(1-e^{-x}\le x\) for \(x\ge0\).
By Lemma~\ref{lem:riccati}, \(w_q(h-y)\le c_\alpha(h-y)^{-\alpha}\)
for \(y<h\). Applying this bound and Tonelli's theorem on the right,
and letting \(q\to\infty\) by monotone convergence on the left, gives
\begin{equation} \label{tg} 
 \Prob(V_{t+h}>0\mid V_t=0)
 \le c_\alpha\int_0^h(h-y)^{-\alpha}
     \E[j_t(y)\mid V_t=0]\dd y .
\end{equation} 
Substitute \eqref{eq:conditional-history-bound} into the right-hand side of
\eqref{tg} and set \(y=hz\). Up to a constant factor, the upper bound is
\[
 \int_0^h (h-y)^{-\alpha}(1+y^{p-\alpha})\dd y
 =\frac{h^{1-\alpha}}{1-\alpha}
  +h^{p+1-2\alpha}\int_0^1(1-z)^{-\alpha}z^{p-\alpha}\dd z .
\]
At \(y=0\), the factor \((h-y)^{-\alpha}\) is bounded for fixed \(h>0\),
and \(y^{p-\alpha}\) is integrable since \(p-\alpha>-1\).
At \(y=h\), \(1+y^{p-\alpha}\) is bounded and \((h-y)^{-\alpha}\)
is integrable since \(\alpha<1\). Since \(p<\alpha\) and \(h\le h_0\),
\(h^{1-\alpha}=h^{p+1-2\alpha}h^{\alpha-p}
\le h_0^{\alpha-p}h^{p+1-2\alpha}\). Thus the conditional probability in \eqref{tg}
is at most \(C h^{p+1-2\alpha}\). The exponent
\(\eta=p-\beta\) is positive by \eqref{eq:exponent}.
\end{proof}

\section{Immigrant processes under size bias}\label{sec:cluster}

We consider \eqref{eq:inverse} with \(v_0=0\). Let \(\eps>0\) and choose
\begin{equation}\label{eq:immigration-pulse}
 j(s)=\frac{\eps}{d}\one_{[0,d]}(s),\qquad d=\eps^{1/\alpha}.
\end{equation}
We interpret this choice of \(j\) as a single immigration pulse of total
mass \(\eps\), arriving at rate \(\eps/d\) until time \(d\).
Let \(U\) denote a nonnegative continuous solution of \eqref{eq:inverse}
with this \(j\) and \(U_0=0\). We call \(U\) the immigrant process.
We take \(s=0\) at the start of the pulse, so \(U_s\) is its variance
\(s\) units of time later.
Its driving martingale \(M^U\) starts at zero,
enters the equation through \(K*\dd M^U\), and has quadratic variation
\(\langle M^U\rangle_s=\sigma^2\int_0^s U_v\dd v\).
The total immigration by time \(s\) is \(A_s=\int_0^s j(v)\dd v
=(\eps/d)\min(s,d)\). Define the integrated variance
\(J_s=\int_0^sU_v\dd v\) and the process
\begin{equation}\label{eq:mass}
 Z_s=\eps+M^U_s=\eps-A_s+(L*U)(s)+\kappa J_s .
\end{equation}
The process \(Z\) is a nonnegative
square-integrable martingale. For \(s<d\), it is strictly positive
since \(\eps-A_s>0\). If \(U\) were identically zero on \([0,d]\),
then \(M^U\) would have zero quadratic variation on that interval,
since \(\langle M^U\rangle_d=\sigma^2\int_0^d U_v\dd v\).
A continuous martingale is constant on intervals where its quadratic
variation is constant \citep{RevuzYor}, so \(M^U_d=M^U_0=0\).
The second line of \eqref{eq:inverse} at \(d\) would then give
\(0=(L*U)(d)=A_d=\eps>0\), a contradiction.
Thus \(U\) is positive on some subinterval of \([0,d]\), so
\((L*U)(s)>0\) for \(s\ge d\).
For a fixed age \(r\), define \(Q\) on \(\F_r\) by
\begin{equation}\label{eq:size-bias}
 \frac{\dd Q}{\dd\Prob}=\frac{Z_r}{\eps}.
\end{equation}
Since \(Z\) is a martingale, the density on \(\F_s\) is \(Z_s/\eps\)
for \(s\le r\).

\begin{lemma}\label{lem:burst}
There exist constants \(c,C,r_0>0\) and \(p_0\in(0,1)\) such that for \(d\le r/8\) and
\(0<r\le r_0\),
\[
 Q\bigl(U_r\ge c r^\beta,\ Z_r\le C r^\alpha\bigr)\ge p_0 .
\]
Moreover, for each \(\gamma>0\), there exists a constant \(C_\gamma>0\), independent of
\(r,\eps\) in this range, with
\begin{equation}\label{eq:env}
 Q\left(\frac{\sigma^2 U_s}{Z_s^2}
     \le C_\gamma s^{-1}(r/s)^{3\gamma}
       \text{ for all }0<s\le r\right)\ge1-p_0/4 .
\end{equation}
\end{lemma}
\begin{proof}
Let \(R_\kappa\) denote the locally integrable kernel satisfying
\(R_\kappa=K-\kappa K*R_\kappa\). Its convolution series is
\(\sum_{n\ge0}(-\kappa)^n K^{*(n+1)}\), with
\(K^{*m}(u)=u^{m\alpha-1}/\Gamma(m\alpha)\) by the beta integral.
The series converges in \(L^1(0,T)\cap L^2(0,T)\) and locally
uniformly on \((0,T]\), and \(R_\kappa(u)\sim K(u)\) at zero.
Let \(m(s)=\E[U_s]\). Subtracting the mean from the first line of
\eqref{eq:inverse} and applying the resolvent formula
\citep{GripenbergLondenStaffans} gives
\begin{equation}\label{eq:immigrant-resolvent}
 U_s=m(s)+\int_0^sR_\kappa(s-v)\dd M^U_v .
\end{equation}
Applying the It\^o isometry to \(M^U\) in \eqref{eq:mass} and using
its quadratic variation from \eqref{eq:inverse} gives
\[
 \E[Z_s^2]=\eps^2+\sigma^2\int_0^s m(v)\dd v .
\]
Using the density in \eqref{eq:size-bias} and taking the covariance
of \(U_r\) with \(M^U_r\) gives
\begin{equation} \label{h1} 
 \E_Q[U_r]=m(r)+\frac{\sigma^2}{\eps}
             \int_0^r R_\kappa(r-s)m(s)\dd s .
\end{equation} 
Taking expectations in the first line of \eqref{eq:inverse} gives
\begin{equation}\label{eq:immigrant-mean}
 m(s)=(K*\dd A)(s)-\kappa(K*m)(s),\qquad \dd A(v)=j(v)\dd v .
\end{equation}
Hence \(m=R_\kappa*j\). Since \(R_\kappa(u)/K(u)\to1\) as \(u\downarrow0\),
choose \(r_0>0\) so that \(R_\kappa(u)\ge K(u)/2\) for \(0<u\le r_0\).
For \(s\in[r/4,r/2]\), the pulse has ended since \(d\le r/8\).
For each \(v\in[0,d]\) we have \(r/8\le s-v\le r/2\), and \(K\)
is decreasing. Thus
\[
 m(s)=\frac{\eps}{d}\int_0^d R_\kappa(s-v)\dd v
 \ge \frac{\eps}{2}K(r/2)
 =\frac{2^{-\alpha}}{\Gamma(\alpha)}\,\eps r^{\alpha-1}.
\]
Since \(R_\kappa(r-s)\ge c r^{\alpha-1}\) on this interval,
restricting the integral in \eqref{h1} to \([r/4,r/2]\) gives
\begin{equation}\label{eq:immigrant-tilted-mean-lower}
 \E_Q[U_r]\ge c r^\beta .
\end{equation}
Since \(K\ge0\) and \(m(v)=\E[U_v]\ge0\), the term \(\kappa(K*m)(s)\)
in \eqref{eq:immigrant-mean} is nonnegative. Thus \(m(s)\le(K*\dd A)(s)\).
Together with \((K*\dd A)(s)\le C\eps s^{\alpha-1}\), this gives
\begin{equation}\label{eq:size-biased-mass-mean}
 \E_Q[Z_r]=\eps^{-1}\E[Z_r^2]\le C r^\alpha .
\end{equation}

For \(2d\le s\le r\), set \(\widetilde U_v=s^{-\beta}U_{sv}\).
The rescaled pulse has mass \(e=\eps/s^\alpha\) and duration
\(e^{1/\alpha}\), and the mean-reversion coefficient is
\(\widetilde\kappa=\kappa s^\alpha\). For \(0<v\le2\), the mean
\(\E[\widetilde U_v]\) is bounded by \(Ce v^{\alpha-1}\) and also
by a constant, since the maximum near
the pulse is of order \(e^{\beta/\alpha}\). We use this first moment
bound to estimate moments of orders \(2,4,8,\ldots\) by induction.
The rescaled driving martingale \(\widetilde M_u=s^{-\alpha}M^U_{su}\)
has quadratic variation \(\dd\langle\widetilde M\rangle_u
=\sigma^2\widetilde U_u\dd u\). Since
\(\widetilde\kappa\le\kappa r_0^\alpha\), the series for the resolvent
gives \(|R_{\widetilde\kappa}(v)|\le C K(v)\) and
\(|R_{\widetilde\kappa}'(v)|\le C v^{\alpha-2}\) on \(0<v\le2\).
Fix the observation time \(v\in(0,2]\) and define
\[
 N^{(v)}_z=\int_0^z R_{\widetilde\kappa}(v-u)\dd\widetilde M_u,
 \qquad 0\le z\le v .
\]
As \(z\) varies, only the upper limit changes. Thus \(N^{(v)}\) is a
martingale in \(z\), by square integrability of the stochastic integral.
At \(z=v\), the rescaled form of \eqref{eq:immigrant-resolvent} gives
\(N^{(v)}_v=\widetilde U_v-\E[\widetilde U_v]\).
For \(m\ge2\), the Burkholder--Davis--Gundy inequality \citep{RevuzYor}
applied to this martingale and the bound on \(R_{\widetilde\kappa}\) give
\[
 \E[|\widetilde U_v-\E[\widetilde U_v]|^m]
 \le C_m\E\left[\left(\int_0^v K(v-u)^2\widetilde U_u\dd u\right)^{m/2}\right].
\]
Let \(I_v=\int_0^v K(v-u)^2\dd u\). Applying Jensen's inequality to
\(x\mapsto x^{m/2}\) with probability measure \(K(v-u)^2\dd u/I_v\)
bounds the right-hand side by
\[
 C_m I_v^{m/2-1}\int_0^v K(v-u)^2\E[\widetilde U_u^{m/2}]\dd u .
\]
The beta integral in the preceding bound, under the induction
hypothesis \(\E[\widetilde U_u^{m/2}]\le C_{m/2}e u^{\alpha-1}\), is
\[
 v^{\beta(m/2-1)}
 \int_0^v (v-u)^{\beta-1}e u^{\alpha-1}\dd u
   = \mathrm B(\beta,\alpha)e v^{\alpha-1+m\beta/2}.
\]
The mean to the \(m\)-th power is bounded by \(C_m e v^{\alpha-1}\)
because the mean is uniformly bounded. This proves
\(\E[\widetilde U_v^m]\le C_m e v^{\alpha-1}\) by induction over powers of two.

We now estimate increments for original times in \([s,2s]\), which
correspond to rescaled times \(v\in[1,2]\). Let \(\ell=d/s\le1/2\)
be the rescaled pulse duration. By \eqref{eq:immigrant-mean} and its
resolvent representation, the mean on the full interval \(0\le v\le2\) is
\[
 \E[\widetilde U_v]=\frac{e}{\ell}
       \int_0^{\min(v,\ell)}R_{\widetilde\kappa}(v-u)\dd u .
\]
For \(1\le v\le2\), the upper limit is \(\ell\) and every lag \(v-u\)
lies in \([1/2,2]\). The derivative of \(R_{\widetilde\kappa}\) is
bounded there, so differentiating under the integral gives
\(\bigl|\frac{\dd}{\dd v}\E[\widetilde U_v]\bigr|\le Ce\).
For two ages with difference \(h\), split their noise increment
at \(1/2\). The early history is bounded in \(m\)-th moment by
\(C_m e h^m\) via the derivative bound, integrating
\(u^{\alpha-1}\) on \([0,1/2]\).
On the remaining interval, the moments of the integrands are
bounded by \(C_m e\). Splitting the kernel difference according
to whether its argument is below \(h\) or above \(h\) gives
an upper bound of \(C h^\beta\) for its squared \(L^2\) norm.
The extra interval contributes at most \(C\int_0^h K(v)^2\dd v=C' h^\beta\).
Thus \(\E[|\widetilde U_v-\widetilde U_u|^m]\le C_m e|v-u|^{mH}\).
Choose \(m\) to be a sufficiently large power of two and take
\(1/m<\nu<H\). The expected
\(m\)-th power of the fractional Sobolev seminorm on \([1,2]\)
is bounded by \(C_m e\int_0^1 h^{m(H-\nu)-1}\dd h\).
The Sobolev embedding \citep[Section~8]{DiNezzaPalatucciValdinoci}
then gives \(\E\bigl[\sup_{1\le v\le2}\widetilde U_v^m\bigr]\le C_m e\).
Returning to the original time scale and applying Cauchy--Schwarz
to the density in \eqref{eq:size-bias} at age \((2s)\wedge r\)
gives the following bound for all sufficiently large powers of two.
By H\"older's inequality under \(Q\), for every fixed \(m\ge2\) we obtain
\begin{equation}\label{eq:cluster-sup}
 \E_Q\left[\sup_{s\le v\le (2s)\wedge r} U_v^m\right]\le C_m s^{m\beta}.
\end{equation}
By \eqref{eq:cluster-sup}, \(\E_Q[U_r^2]\le C r^{2\beta}\), and
\eqref{eq:immigrant-tilted-mean-lower} gives \(\E_Q[U_r]\ge c r^\beta\). Applying the
Paley--Zygmund inequality \citep{Durrett} to the nonnegative random
variable \(U_r\) at half its mean gives
\[
 Q\bigl(U_r\ge \tfrac{c}{2}r^\beta\bigr)
 \ge Q\bigl(U_r\ge \tfrac12\E_Q[U_r]\bigr)
 \ge \frac{(\E_Q[U_r])^2}{4\E_Q[U_r^2]}
 \ge \frac{c^2}{4C}.
\]
The bound on \(\E_Q[Z_r]\) in \eqref{eq:size-biased-mass-mean} and
Markov's inequality then give the first assertion.

To bound \(1/Z_v\) in \eqref{eq:env}, we first estimate the
probability that the integrated variance \(J_s\) is small. We claim
\begin{equation}\label{eq:lower-tail}
 Q(J_s\le x s^{2\alpha})\le C\sqrt{x},\qquad \textrm{for all }
       2d\le s\le r,\, 0<x\le1 .
\end{equation}
Apply \eqref{eq:conditional-transform} at time zero with density
\(f=q+\lambda(L+\kappa)\), using \eqref{eq:mass}.
The Riccati equation \eqref{eq:riccati} becomes
\begin{equation}\label{eq:immigrant-caputo-riccati}
 \cD w=q+\kappa\lambda-\kappa w-aw^2,\qquad w(0)=\lambda.
\end{equation}
Let \(k\) be the right derivative of \(w\) with respect to \(\lambda\)
at \(\lambda=0\). Differentiation
of the Volterra equation gives
\(\cD k=\kappa(1-k)-2awk\), \(k(0)=1\).
This differentiation is valid on bounded intervals, by the
difference quotient equation and the Gronwall inequality for Volterra
equations \citep{GripenbergLondenStaffans}. In particular,
\(0\le k\le1\) by comparison. 

Define the Mittag--Leffler function by
\(E_\alpha(z)=\sum_{n\ge0}z^n/\Gamma(1+n\alpha)\). The function
\(c_1\sqrt q(1-E_\alpha(-\sqrt q\,v^\alpha))\) is a lower
comparison function for the solution \(w\) of \eqref{eq:immigrant-caputo-riccati}
with \(\lambda=0\), for \(q\ge1\) and sufficiently small \(c_1>0\).
Indeed, its Caputo derivative is at most \(c_1 q\), while the
right-hand side of the Riccati equation is bounded below by
\(q-\kappa c_1\sqrt q-a c_1^2 q\). Hence on
\([u/2,u]\) we have \(w\ge c\sqrt q\) if
\(\sqrt q\,u^\alpha\ge1\). For \(k\), take the supersolution
equal to one up to \(u/2\), and on \([u/2,u]\) use the
constant-coefficient fractional relaxation with rate
\(\kappa+2ac\sqrt q\) and forcing \(\kappa\).
The bound \(E_\alpha(-x)\le C/(1+x)\) gives
\(k(u)\le C/(\sqrt q\,u^\alpha)\) for bounded \(u\).
For \(\lambda>0\), \(t\mapsto E_\alpha(-\lambda t^\alpha)\) is
nonnegative and decreasing by \citet[p.~1115]{Pollard}. Its Laplace transform is
\(z^{\alpha-1}/(z^\alpha+\lambda)\) for \(z>0\)
by \citet[Section~1.9, formula~(1.9.13)]{KilbasSrivastavaTrujillo}
and analytic continuation from \(z>\lambda^{1/\alpha}\), since
\(E_\alpha(-\lambda t^\alpha)\) is bounded. The stated bound also
follows by evaluating this transform at \(z=1/t\) and using
monotonicity on \([0,t]\).

Since \(s\ge2d\), the deterministic remainder \(\eps-A_s\)
in \eqref{eq:mass} vanishes. For every immigration time \(v\in[0,d]\),
we have \(s-v\ge s/2\). Differentiating the transform at
\(\lambda=0\) and using the bound on \(k\) therefore gives
\[
 \E_Q[e^{-qJ_s}]
 =\eps^{-1}\E[Z_s e^{-qJ_s}]
 \le \frac{C}{\sqrt q\,s^\alpha}
\]
when \(q\ge C s^{-2\alpha}\). This implies
\eqref{eq:lower-tail} by taking \(q\) of order
\(x^{-1}s^{-2\alpha}\).

For \(s\le v\le 2s\), \eqref{eq:mass} gives \(Z_v\ge (L*U)(v)\)
since \(A_v\le\eps\) and \(\kappa J_v\ge0\). As \(U\ge0\) and \(L\)
is nonnegative and decreasing, we have
\[
 (L*U)(v)\ge\int_0^s L(v-u)U_u\dd u
 \ge L(2s)\int_0^s U_u\dd u=L(2s)J_s,
\]
where the second inequality uses \(v-u\le 2s\) for \(0\le u<s\).

To control both \(Z_v\) and \(U_v\) throughout \([s,2s]\), take
\(s=r2^{-j-1}\) for each integer \(j\ge0\) such that \(s\ge2d\).
For \(0<c_2\le1\), \eqref{eq:lower-tail} with \(x=c_2(s/r)^\gamma\)
and Markov's inequality applied to \eqref{eq:cluster-sup} with \(m=2\) give
\[
\begin{aligned}
 Q\bigl(J_s\le c_2s^{2\alpha}(s/r)^\gamma\bigr)
   &\le C\sqrt{c_2}\,(s/r)^{\gamma/2},\\
 Q\Bigl(\sup_{s\le v\le2s}U_v>C_2s^\beta(r/s)^\gamma\Bigr)
   &\le C C_2^{-2}(s/r)^{2\gamma}.
\end{aligned}
\]
Since \(s/r=2^{-j-1}\), both right-hand sides form summable geometric
series in \(j\). By the union bound, the probability that either event
occurs on any of these intervals is at most
\(C_\gamma(\sqrt{c_2}+C_2^{-2})\). Choose \(c_2\) small and \(C_2\)
large so that this is at most \(p_0/8\), uniformly in \(r\) and \(d\).
Outside this event, \(Z_v\ge L(2s)J_s\ge c c_2s^\alpha(s/r)^\gamma\)
and \(U_v\le C_2s^\beta(r/s)^\gamma\) throughout every such interval.

For the remaining ages up to \(4d\), scale by \(d\).
The rescaled pulse has unit mass and duration. The mean of the
rescaled variance has a uniform H\"older bound, so the preceding
moment and increment estimates apply down to zero. Thus
\(\E_Q\bigl[\sup_{0\le v\le4d} U_v^m\bigr]\le C_m d^{m\beta}\).
On \([0,d/2]\),
\(Z_v\ge\eps/2\). For \(d/2\le v\le4d\),
\(Z_v\ge L(4d)J_{d/4}\). By age \(d/8\) the pulse has supplied
mass \(\eps/8\), so the lower bound on \(w\) gives
\(\E[e^{-qJ_{d/4}}]\le e^{-c\eps\sqrt q}\) when
\(q\ge C d^{-2\alpha}\). Since
\(\E[Z_{d/4}^2]\le C\eps^2\), Cauchy--Schwarz gives
\(\E_Q[e^{-qJ_{d/4}}]\le C e^{-c'\eps\sqrt q}\) in this range.
These estimates give the same two thresholds, with \(d\) in
place of a dyadic age. Combining the bounds proves
\eqref{eq:env}, since \(\beta-2\alpha=-1\).
\end{proof}

For a cluster born at time \(t_i\), Lemma~\ref{lem:burst} also
holds conditionally on \(\F_{t_i}\). The cluster is zero up to
\(t_i\) and its subsequent immigration rate is deterministic, so
the conditional transforms and martingale estimates above have the same constants.

\section{Coupling and separation}\label{sec:coupling}

Fix \(T>0\) and use an immigration mesh \(\eps/b\).
For small \(\eps\), the pulse width \(d\) in \eqref{eq:immigration-pulse} is
smaller than this mesh. Let \(n_\eps=\lceil bT/\eps\rceil\) and
\(t_i=(i-1)\eps/b\) for \(i=1,\ldots,n_\eps\), so the \(t_i\) are the
pulse times in \([0,T)\). Define the total variance by
\begin{equation}\label{eq:total-variance}
 X^\eps_t=U^0_t+\sum_{i=1}^{n_\eps}U^i_t,\qquad 0\le t\le T.
\end{equation}
Here \(U^0\) solves \eqref{eq:inverse} with \(j=v_0L\), corresponding
to initial variance \(v_0\) and zero immigration. For \(1\le i\le n_\eps\),
\(U^i_t=0\) for \(t\le t_i\), and the process \(s\mapsto U^i_{t_i+s}\)
solves \eqref{eq:inverse} with initial variance zero and pulse rate
\(j\) given by \eqref{eq:immigration-pulse}.
The process \(Y^\eps\) solves the variance equation in \eqref{eq:model}
with initial variance \(v_0\) and constant immigration rate \(b=\kappa\theta\).
Let \(M^i\) and \(M^Y\)
denote the martingales driving \(U^i\) and \(Y^\eps\), respectively.
We couple them so that
\begin{equation}\label{eq:brackets}
 \frac{\dd\langle M^i,M^j\rangle_t}{\dd t}
 =\one_{\{i=j\}}\sigma^2 U_t^i,\qquad
 \frac{\dd\langle M^i,M^Y\rangle_t}{\dd t}
 =\sigma^2\frac{U_t^i\sqrt{Y_t^\eps}}{\sqrt{X_t^\eps}},
 \qquad
 \frac{\dd\langle M^Y\rangle_t}{\dd t}=\sigma^2Y_t^\eps .
\end{equation}
We take the ratio above to be zero when \(X_t^\eps=0\).
Let \(B\) be a Brownian motion and let \(\mathbf W=(W^0,\ldots,W^{n_\eps})\) be a
standard \((n_\eps+1)\)-dimensional Brownian motion independent of \(B\),
with coordinate \(W^i\) corresponding to \(U^i\) for \(0\le i\le n_\eps\).
For \(X^\eps>0\),
set \(u_i=\sqrt{U^i/X^\eps}\). Use the vector of increments
\(u\dd B+(I-uu^\top)\dd\mathbf W\) for the components and \(\dd B\)
for \(Y^\eps\), where \(I\) is the identity matrix. Since
\(\sum_i u_i^2=1\), this gives \eqref{eq:brackets}.
The diffusion coefficient of component \(i\) extends continuously
by zero to \(X^\eps=0\), since its squared norm is \(\sigma^2 U^i\).
In particular, the aggregate noise of \(X^\eps\) is
\(\sigma\sqrt{X^\eps}\dd B\) in this representation.

\subsection{Existence of the coupled approximations}\label{sec:coupled-approximations}

For a fixed immigration mesh, approximate \(K\) by finite positive sums
\(K_n(t)=\sum_k c_{n,k} e^{-x_{n,k}t}\), with positive rates.
The gamma integral for \(K\) in \eqref{eq:kernels} gives
\[
 K(t)=\int_0^\infty e^{-xt}\,
       \frac{x^{-\alpha}}{\Gamma(\alpha)\Gamma(1-\alpha)}\dd x .
\]
It yields approximations
\(K_n\le K\), converging pointwise on \((0,\infty)\), with
\(|K_n'(t)|\le C t^{\alpha-2}\). For example, truncate the Laplace
measure to compact intervals increasing to \((0,\infty)\) and use
right-endpoint sums. Choose meshes whose widths tend to zero on each
compact subinterval and whose consecutive rates differ by at most a
factor of two. Let \(L_n\) denote the resolvent
of the first kind for \(K_n\). It is the measure satisfying
\begin{equation}\label{eq:smooth-resolvent}
 \int_{[0,t]}K_n(t-s)L_n(\dd s)=1,\qquad
 L_n(\dd s)=K_n(0)^{-1}\delta_0(\dd s)+\ell_n(s)\dd s .
\end{equation}
Define the Laplace transform
\(\widehat K_n(z)=\int_0^\infty e^{-zt}K_n(t)\dd t\)
for \(\operatorname{Re}z>0\). Its continuation is a rational function.
The zeros of \(\widehat K_n\) interlace its real negative
poles, since \(\widehat K_n'(z)<0\) on each interval between
poles. The partial fractions of \(1/(z\widehat K_n(z))\) thus
give \(\ell_n\) as a nonnegative sum of exponentials and a
constant. At a zero \(z<0\) of \(\widehat K_n\) the
residue is \(1/(z\widehat K_n'(z))>0\).

For each coordinate \(U^0,\ldots,U^{n_\eps},Y^\eps\), let \(V\) denote its
approximation with kernel \(K_n\), \(v\) its initial value, \(b_V\)
its immigration rate, and \(M\) its driving martingale. The variance
equation with kernel \(K_n\) is
\begin{equation}\label{eq:smooth-coordinate}
 V_t-v=\int_0^t K_n(t-s)\bigl(b_V(s)-\kappa V_s\bigr)\dd s
       +\int_0^t K_n(t-s)\dd M_s .
\end{equation}
Since \(L_n*K_n=1\) by \eqref{eq:smooth-resolvent}, convolving
\eqref{eq:smooth-coordinate} with \(L_n\) and applying stochastic
Fubini \citep[Chapter~IV]{Protter} gives
\[
 \frac{V_t-v}{K_n(0)}+\int_0^t\ell_n(t-s)(V_s-v)\dd s
 =\int_0^t(b_V(s)-\kappa V_s)\dd s+M_t .
\]
The integral on the left has derivative
\[
 \ell_n(0)V_t+\int_0^t\ell_n'(t-s)V_s\dd s-v\ell_n(t),
\]
by the Leibniz rule, since \(V\) is continuous and \(\ell_n\) is smooth.
Taking differentials and solving for \(\dd V_t\) thus gives
\begin{equation}\label{eq:smooth-coordinate-drift}
\begin{aligned}
 \dd V_t={}&K_n(0)\left(b_V(t)+v\ell_n(t)
       -(\kappa+\ell_n(0))V_t
       -\int_0^t \ell_n'(t-s)V_s\dd s\right)\dd t
       +K_n(0)\dd M_t .
\end{aligned}
\end{equation}

To construct a solution, first extend the coefficients to all real
variance values by evaluating them at the positive parts
\(x^+=\max(x,0)\) of the variance coordinates. In the coupling above,
the total variance is then the sum of the positive parts of the components.
To represent the memory term in \eqref{eq:smooth-coordinate-drift},
express \(-\ell_n'(u)\) as a finite sum of terms \(a_x e^{-xu}\) with
\(a_x,x>0\). For each such rate \(x\) and each coordinate \(V\), introduce
\[
 H^{V,x}_t=\int_0^t e^{-x(t-s)}V_s^+\dd s,\qquad
 \dd H^{V,x}_t=(V_t^+-xH^{V,x}_t)\dd t .
\]
The memory term is then \(\sum_x a_x H^{V,x}_t\).
Together the variances and these auxiliary variables satisfy a
finite-dimensional SDE. Its coefficients are continuous in the state
variables and have at most linear growth. The immigration rates have
only finitely many jumps, so weak existence follows by applying
\citet[Chapter~5]{KaratzasShreve} on each interval between jumps.

It remains to check that each variance stays nonnegative. When
\(V_t\le0\), its diffusion coefficient vanishes because it contains
the factor \(\sqrt{V_t^+}\). Its drift is then
\(K_n(0)(b_V(t)+v\ell_n(t)+\sum_x a_x H^{V,x}_t)\ge0\).
Apply the It\^o--Tanaka formula \citep{RevuzYor} to
\((V_t^-)^2\), where \(V_t^-=\max(-V_t,0)\). The martingale and
quadratic variation terms vanish, and the drift contribution is
nonpositive. Hence \((V_t^-)^2\le(v^-)^2=0\) for all \(t\).
Thus \(V_t^+=V_t\) for every coordinate, and the constructed solution
satisfies \eqref{eq:smooth-coordinate} with the covariations
in \eqref{eq:brackets}.

For a fixed mesh, the deterministic inputs are bounded. The kernel
bound and derivative bound give, uniformly in \(n\),
\begin{equation}\label{eq:kernel-increments}
 \int_0^h K_n(s)^2\dd s
  +\int_0^T |K_n(s+h)-K_n(s)|^2\dd s\le C h^{2H}.
\end{equation}
Indeed, use the pointwise bound by \(K\) for arguments at most
\(h\), and use the derivative bound with the mean value theorem
for larger arguments.
For each variance coordinate \(V\) in \eqref{eq:smooth-coordinate}
and \(p\ge2\), define its \(p\)-th moment at time \(t\) by
\(m_p(t)=\E[V_t^p]\). The Burkholder--Davis--Gundy inequalities
\citep{RevuzYor} give
\begin{equation}\label{eq:moment-bound}
 m_p(t)\le C\left(1+\int_0^t
       (K(t-s)+K(t-s)^2)m_p(s)\dd s\right).
\end{equation}
The constant is uniform when the deterministic convolutions
are uniformly bounded. Since \(K+K^2\) is integrable, choose
an interval length \(\Delta\) on which \(C\int_0^\Delta(K+K^2)<1/2\).
Taking successive suprema over intervals of length \(\Delta\)
in \eqref{eq:moment-bound} gives a uniform bound on \([0,T]\).
The increment estimate \eqref{eq:kernel-increments} and the
Kolmogorov tightness criterion \citep{Billingsley} then give tightness of the variance coordinates and
the martingales in the uniform topology on continuous paths. To identify the fractional
equations, convolve the smooth-kernel equations with \(L\).
The deterministic kernels \(L*K_n\) take values in \([0,1]\)
and converge to one for every positive argument. By the It\^o
isometry and dominated convergence, at each fixed time the difference
between the stochastic convolution with \(L*K_n\) and the corresponding
martingale tends to zero in \(L^2\). Dominated convergence also
applies to the drift integrals. The
martingale and bracket identities pass to a limit by testing
against bounded continuous functions of the past, using uniform
integrability. The bracket densities in \eqref{eq:brackets}
are continuous in the nonnegative coordinates. Equations
\eqref{eq:inverse} then give the required fractional
approximations with the stated input.

To recover a common Brownian driver, let \(X,Y\) denote the two
aggregate variances at this fixed mesh. By \eqref{eq:brackets},
their driving martingales \(M^X,M^Y\) have quadratic variation
densities \(\sigma^2X,\sigma^2Y\) and quadratic covariation density
\(\sigma^2\sqrt{XY}\). On \(\{X+Y>0\}\), define
\(\dd B=(\dd M^X+\dd M^Y)/(\sigma(\sqrt X+\sqrt Y))\).
On \(\{X=Y=0\}\), use increments of an independent Brownian motion.
Then \(\langle B\rangle_t=t\), so \(B\) is Brownian by L\'evy's
characterization \citep{RevuzYor}. Since
\(\dd\langle B,M^X\rangle_t=\sigma\sqrt{X_t}\dd t\), the difference
\(M^X-\int_0^\cdot\sigma\sqrt{X_s}\dd B_s\) has zero quadratic
variation and hence vanishes. The same argument applies to \(M^Y\).

\subsection{Control of the competing process}

Consider a component \(U^i\) whose immigration pulse starts at
\(t_i\in I=[T/3,2T/3]\). Fix \(r<T/6\), to be decreased below.
Measuring time from the start of the pulse, define
\(U_s=U^i_{t_i+s}\), \(Y_s=Y^\eps_{t_i+s}\), and
\(X_s=X^\eps_{t_i+s}\). First condition on \(Y_0=0\). Under this
conditional law, change measure by the density \(Z_r/\eps\) of
the cluster \(U\) in \eqref{eq:size-bias}. Denote the resulting law
by \(Q\). The density has conditional mean one given \(\F_{t_i}\), so
the change of measure preserves the conditional law of the past.
Proposition~\ref{prop:boundary} gives a uniform positive lower
bound for the probability of \(Y_0=0\) under the original law.

Under \(Q\), the Brownian motion \(B\) shared by \(X\) and \(Y\)
acquires drift
\begin{equation}\label{eq:competing-drift}
 \zeta_s=\frac{\sigma U_s}{Z_s\sqrt{X_s}},
 \qquad
 \zeta_s^2\le \frac{\sigma^2U_s}{Z_s^2},
\end{equation}
with the ratio set to zero on \(\{X_s=0\}\).
The drift formula follows from \eqref{eq:brackets}, or from
the covariation of \(B\) with \(M^U\).
In the equation for \(Y\) this drift is multiplied by \(\sigma\sqrt{Y_s}\).
It therefore suffices to remove \(h_s=\zeta_s\one_{\{Y_s>0\}}\).
Let \(\tau_g\) be the first time the bound in \eqref{eq:env} fails and let
\(\tau_\delta\) be the first age \(t\) at which the accumulated cost
\(\int_0^{t\wedge\tau_g} h_s^2\dd s\) reaches
\(\delta>0\). Stop at
\(\tau=r\wedge\tau_g\wedge\tau_\delta\).
Under \(Q\), use Girsanov's theorem \citep{RevuzYor} a second time
to remove \(h\) up to \(\tau\). Denote the resulting law by \(R\).
Since \(\int_0^\tau h_s^2\dd s\le\delta\), Novikov's condition
holds and the stochastic exponential has conditional mean one at birth.
The relative entropy of \(Q\) with respect to \(R\) is at most
\(\delta/2\), and Pinsker's
inequality \citep[Lemma~2.5]{Tsybakov} gives
\(\|Q-R\|_{\mathrm{TV}}\le\sqrt\delta/2\), with total variation
defined as \(\sup_A|Q(A)-R(A)|\).
In time measured from \(t_i\), the Brownian motions under \(Q\) and \(R\)
are, respectively,
\[
 B^Q_s=B_{t_i+s}-B_{t_i}-\int_0^s\zeta_u\dd u,\qquad
 B^R_s=B^Q_s+\int_0^{s\wedge\tau}h_u\dd u,\qquad 0\le s\le r .
\]
Before \(\tau\), the residual drift \(\zeta-h\) is multiplied
by \(\sqrt Y\) and contributes zero to the competitor's equation.
The entropy bound follows by taking the \(Q\)-expectation of
\(-\log(\dd R/\dd Q)\). Its stochastic integral has zero
expectation by the stopped quadratic cost bound.

Fix \(q>0\) and \(0<s\le r\). For \(0\le u\le s\), define
\(D_u=\E[1-e^{-qY_s}\mid\F_{t_i+u}]\) under the original law.
Equation \eqref{eq:conditional-transform} expresses \(D_u\) in
terms of the variance history up to \(t_i+u\). Evaluate the same
function of the history under \(R\). Up to \(\tau\), the additional
drift in the equation for \(Y\) vanishes, so the stochastic
exponential in \eqref{eq:transform-id} gives the same martingale
differential. Hence \(D_{u\wedge\tau}\) is a bounded \(R\)-martingale
for \(u\le s\). Its value at birth has the same mean under \(R\) as
under the original law conditioned on \(Y_0=0\). Since \(D\ge0\) and
\(D_{s\wedge\tau}=1-e^{-qY_s}\) on \(\{\tau\ge s\}\), we obtain
\[
 \E_R[(1-e^{-qY_s})\one_{\{\tau\ge s\}}]
 \le \E_R[D_{s\wedge\tau}]=\E_R[D_0]
 =\E[1-e^{-qY_s}\mid Y_0=0].
\]
Letting \(q\to\infty\) and applying Proposition~\ref{prop:boundary} gives
\begin{equation}\label{eq:stopped-occupation}
 R(\tau\ge s,\ Y_s>0)\le\Prob(Y_s>0\mid Y_0=0)\le C s^\eta .
\end{equation}

Take \(0<\gamma<\eta/3\). By \eqref{eq:env},
\eqref{eq:competing-drift}, and \eqref{eq:stopped-occupation},
\begin{equation}\label{eq:occupation-cost}
 \E_R\left[\int_0^\tau h_s^2\dd s\right]
 \le C_\gamma\int_0^r s^{-1}(r/s)^{3\gamma}s^\eta\dd s
 \le C r^\eta .
\end{equation}
By Markov's inequality \citep{Durrett} and \eqref{eq:occupation-cost}, the \(Q\)-probability of reaching the cost
threshold by \(r\) before the envelope fails is at most
\(Cr^\eta/\delta+\sqrt\delta/2\). The \(Q\)-probability of
\(Y_r>0\) with neither cutoff reached is at most
\(Cr^\eta+\sqrt\delta/2\). By Lemma~\ref{lem:burst} the
envelope fails with probability at most \(p_0/4\).
Take \(\delta=r^{2\eta/3}\) and then fix \(r>0\) sufficiently
small. The event \(\{U_r\ge c r^\beta,\ Z_r\le C r^\alpha,\ Y_r=0\}\)
then has \(Q\)-probability bounded below by a positive constant,
uniformly over pulse times \(t_i\in I\) and small \(\eps\). On this event
the inverse density \(\eps/Z_r\) is at least \(\eps/(Cr^\alpha)\).
Multiplying by the original probability of \(Y_0=0\), which is
uniformly bounded below by Proposition~\ref{prop:boundary}, gives
\begin{equation}\label{eq:one-separation}
 \Prob(U^i_{t_i+r}\ge c r^\beta,\ Y^\eps_{t_i+r}=0)
     \ge c_r\eps .
\end{equation}

\subsection{A separation probability uniform in the mesh}

Let \(N_\eps\) count the immigration pulses starting at times \(t_i\in I\)
for which \(U^i_{t_i+r}\ge c r^\beta\) and \(Y^\eps_{t_i+r}=0\).
Since successive pulses start \(\eps/b\) apart, the number starting in
\(I\) is of order \(\eps^{-1}\). Summing \eqref{eq:one-separation}
over these pulses gives a positive lower bound for \(\E[N_\eps]\).
For the pulse starting at \(t_i\), the mean equation
\eqref{eq:immigrant-mean} at age \(r\) and the rate in
\eqref{eq:immigration-pulse} give
\begin{equation}\label{eq:pulse-mean-upper}
 \E[U^i_{t_i+r}]\le\frac{\eps}{d}\int_0^d K(r-u)\dd u
 \le \eps K(7r/8).
\end{equation}
The first inequality uses \(\kappa(K*m)(r)\ge0\). The second uses
\(r-u\ge r-d\ge7r/8\) and the fact that \(K\) is decreasing.
For \(i\ne j\), the martingales \(M^i,M^j\) have zero quadratic
covariation by \eqref{eq:brackets}. Applying the It\^o isometry
to the two stochastic integrals in the resolvent representation
\eqref{eq:immigrant-resolvent} therefore gives zero covariance between
\(U^i_{t_i+r}\) and \(U^j_{t_j+r}\). By Markov's inequality for their
nonnegative product and the mean bound \eqref{eq:pulse-mean-upper},
\begin{equation}\label{eq:pulse-pair-upper}
 \Prob\bigl(U^i_{t_i+r}\ge cr^\beta,\ U^j_{t_j+r}\ge cr^\beta\bigr)
 \le \frac{\E[U^i_{t_i+r}U^j_{t_j+r}]}{(cr^\beta)^2}
 = \frac{\E[U^i_{t_i+r}]\E[U^j_{t_j+r}]}{(cr^\beta)^2}
 \le C_r\eps^2 .
\end{equation}
Let \(E_i\) denote the event counted by \(N_\eps\) for the pulse at
\(t_i\in I\), and let \(m_\eps\) be the number of such pulse times in \(I\).
By Markov's inequality and \eqref{eq:pulse-mean-upper},
\(\Prob(E_i)\le \E[U^i_{t_i+r}]/(cr^\beta)\le C_r\eps\).
For \(i\ne j\), \eqref{eq:pulse-pair-upper} gives
\(\Prob(E_i\cap E_j)\le C_r\eps^2\). Squaring
\(N_\eps=\sum_{i:t_i\in I}\one_{E_i}\) and taking expectations gives
\[
 \E[N_\eps^2]
 =\sum_{i:t_i\in I}\Prob(E_i)
  +2\sum_{\substack{i<j\\t_i,t_j\in I}}\Prob(E_i\cap E_j)
 \le C_r\bigl(m_\eps\eps+m_\eps(m_\eps-1)\eps^2\bigr).
\]
Since \(m_\eps\le 1+b|I|/\eps\), the right-hand side is bounded
uniformly as \(\eps\downarrow0\).
Cauchy--Schwarz yields
\(\Prob(N_\eps>0)\ge(\E[N_\eps])^2/\E[N_\eps^2]\).
On \(\{N_\eps>0\}\), at least one pulse starting at \(t_i\in I\) satisfies
\(X^\eps_{t_i+r}\ge U^i_{t_i+r}\ge cr^\beta\) and \(Y^\eps_{t_i+r}=0\).
Thus there exist constants \(\ell,p_*>0\), independent of \(\eps\), such that
\begin{equation}\label{eq:uniform-separation}
 \Prob\left(\sup_{t\le T}|X_t^\eps-Y_t^\eps|\ge\ell\right)
       \ge p_* .
\end{equation}

\section{\texorpdfstring{Proof of Theorem~\ref{thm:main}}{Proof of the main theorem}}\label{sec:limit}

\begin{proof}[Proof of Theorem~\ref{thm:main}]
Let \(A^\eps_t\) denote the total immigration received up to time \(t\)
by the process \(X^\eps\) defined in \eqref{eq:total-variance}. As \(\eps\downarrow0\), \(A^\eps_t\to bt\)
uniformly on \([0,T]\). Also
\(K*\dd A^\eps\to b K*1\) uniformly on \([0,T]\).
To see this at time \(t\), consider the mesh cell containing \(t\)
and the preceding cell, if present. By \eqref{eq:immigration-pulse},
each cell receives immigration at rate \(\eps/d\) for at most \(d\) units of time.
Since \(K\) in \eqref{eq:kernels} is decreasing, its integral over
the lags contributed by either pulse is at most \(\int_0^d K(u)\dd u\).
Thus the two pulses together contribute at most
\[
 2\frac{\eps}{d}\int_0^d K(u)\dd u
 =\frac{2\eps d^{\alpha-1}}{\Gamma(1+\alpha)}
 =\frac{2d^\beta}{\Gamma(1+\alpha)},
\]
where \(\eps=d^\alpha\) by \eqref{eq:immigration-pulse} and
\(\beta=2\alpha-1\). For the constant immigration rate \(b\), the
same two cells contribute at most
\[
 b\int_0^{2\eps/b}K(u)\dd u
 =\frac{b(2\eps/b)^\alpha}{\Gamma(1+\alpha)},
\]
since their combined length is at most \(2\eps/b\). This bound is
of order \(\eps^\alpha\), uniformly in \(t\).
On earlier cells the mass of the pulse is the mass of the
constant input on the cell. Shifting it within the cell
changes the convolution by at most the cell mass times the
oscillation of the decreasing kernel. The sum telescopes
to a bound of order \(\eps^\alpha\).

Summing \eqref{eq:inverse} over the components of \(X^\eps\) in
\eqref{eq:total-variance} and using \eqref{eq:model} for \(Y^\eps\) gives
\begin{equation}\label{eq:aggregate-variance}
\begin{aligned}
 X^\eps &= v_0+K*\dd A^\eps-\kappa K*X^\eps+K*\dd M^{X,\eps},\\
 Y^\eps &= v_0+b K*1-\kappa K*Y^\eps+K*\dd M^{Y,\eps},
\end{aligned}
\end{equation}
where \(M^{X,\eps}=\sum_{i=0}^{n_\eps} M^i\) and \(M^{Y,\eps}\)
denotes the martingale driving \(Y^\eps\).
The deterministic convolutions in \eqref{eq:aggregate-variance} are
\(K*\dd A^\eps\) and \(b K*1\), respectively. Both are bounded
uniformly in \(t\in[0,T]\) and small \(\eps\), since the first
converges uniformly to the second and
\((b K*1)(t)=bt^\alpha/\Gamma(1+\alpha)\).
Applying \eqref{eq:moment-bound}
gives uniformly bounded moments on \([0,T]\). The
squared \(L^2\) bound \eqref{eq:kernel-increments} also holds for \(K\).
It gives an upper bound of order \(|t-s|^{mH}\) for the \(m\)-th
moment of each stochastic convolution increment. For the drift
convolution the corresponding bound is of order \(|t-s|^{m\alpha}\).
Since the deterministic
convolutions converge uniformly, the paths are jointly tight
in \(C([0,T],\R_+)^2\).

The aggregate martingales can be recovered from the paths. For example,
\[
 M^{X,\eps}_t=(L*(X^\eps-v_0))(t)-A^\eps_t
                         +\kappa\int_0^t X_s^\eps\dd s .
\]
Convolution with \(L\) is continuous in the uniform norm since
\(\|L*f\|_\infty\le\|L\|_{L^1(0,T)}\|f\|_\infty\). The ordinary
integral is continuous in the same norm, and \(A^\eps_t\to bt\) uniformly.
The analogous statement holds for \(Y^\eps\).
By tightness, choose a subsequence along which the laws of
\((X^\eps,Y^\eps)\) converge weakly, and denote the limiting coordinate
processes by \((X,Y)\). The recovery formula above, with \(A^\eps_t\)
replaced by \(bt\), defines \(M^X\) from \(X\) and \(M^Y\) from \(Y\).
We show that these are martingales in the joint filtration and that
their quadratic covariation is preserved in the limit.

For example, summing \eqref{eq:brackets} over the components of
\(X^\eps\) shows that
\[
 M^{X,\eps}_t M^{Y,\eps}_t
 -\sigma^2\int_0^t\sqrt{X^\eps_u Y^\eps_u}\dd u
\]
is a martingale for each mesh.
Thus for \(s<t\) its increment from \(s\) to \(t\) has zero expectation
when multiplied by any bounded continuous function of the values of
\((X^\eps,Y^\eps)\) at finitely many times up to \(s\). The recovery
formulas and the integral in this display are continuous in the
uniform norm. The moment bounds from \eqref{eq:moment-bound} give
uniform integrability, so the same expectation is zero in the limit.
A monotone class argument extends this identity to every bounded
random variable measurable with respect to the joint past at \(s\).
The same test applies to each martingale and to its square minus its
quadratic variation. Consequently, in the usual augmentation of the
joint natural filtration \citep{RevuzYor}, \(M^X,M^Y\) are martingales with
\[
 \dd\langle M^X\rangle_t=\sigma^2 X_t\dd t,\qquad
 \dd\langle M^Y\rangle_t=\sigma^2 Y_t\dd t,\qquad
 \dd\langle M^X,M^Y\rangle_t=\sigma^2\sqrt{X_tY_t}\dd t .
\]
With these three identities, the construction in
Section~\ref{sec:coupled-approximations} gives a single Brownian motion
\(B\) such that \(\dd M^X_t=\sigma\sqrt{X_t}\dd B_t\) and
\(\dd M^Y_t=\sigma\sqrt{Y_t}\dd B_t\). Convolving the two recovery
formulas with \(K\) as in \eqref{eq:inverse} now shows that both
\(X\) and \(Y\) solve the variance equation in \eqref{eq:model} with
initial variance \(v_0\), constant immigration rate \(b\), and this same \(B\).

The set in \eqref{eq:uniform-separation} is closed in the
uniform topology. The Portmanteau theorem \citep{Billingsley}
gives probability at least
\(p_*\) for the same separation under the limiting law.
To obtain the asset prices, adjoin a Brownian motion
\(B^\perp\) independent of the joint system and use
\(W=\rho B+\sqrt{1-\rho^2}B^\perp\) to drive the price equation
in \eqref{eq:model} for both variances. The resulting solutions differ
on the event that their variances separate, which has probability
at least \(p_*\).
\end{proof}

\end{document}